\documentclass[preprint,12pt]{elsarticle}
\usepackage[T1]{fontenc}
\usepackage[utf8]{inputenc}
\usepackage{lmodern,amssymb,amsthm,mathtools,microtype}
\usepackage{xcolor,tikz}
\usepackage{hyperref}
\usepackage{bookmark}
\definecolor{linkblue}{RGB}{21,67,99}
\definecolor{curve}{RGB}{0,89,102}
\hypersetup{colorlinks=true,linkcolor=linkblue,citecolor=linkblue,urlcolor=linkblue,
  pdftitle={Spectral variation and complex symmetry for Toeplitz operators},
  pdfauthor={Marcos S. Ferreira},
  pdfkeywords={Toeplitz operator, spectral continuity, complex symmetry, essential spectrum, jump discontinuity}}
\newtheorem{theorem}{Theorem}[section]
\newtheorem{lemma}[theorem]{Lemma}
\newtheorem{proposition}[theorem]{Proposition}
\newtheorem{corollary}[theorem]{Corollary}
\theoremstyle{definition}
\newtheorem{example}[theorem]{Example}
\theoremstyle{remark}
\newtheorem{remark}[theorem]{Remark}
\numberwithin{equation}{section}
\newcommand{\T}{\mathbb T}
\newcommand{\D}{\mathbb D}
\newcommand{\C}{\mathbb C}
\newcommand{\R}{\mathbb R}
\newcommand{\Z}{\mathbb Z}
\newcommand{\Toep}{\mathcal T}
\newcommand{\se}{\sigma_{\mathrm e}}
\newcommand{\Linfty}{L^\infty(\T)}
\newcommand{\PC}{\mathrm{PC}}
\newcommand{\norm}[1]{\lVert #1\rVert}

\newcommand{\clD}{\overline{\D}}
\newcommand{\dH}{d_{\mathrm H}}
\DeclareMathOperator{\essran}{ess\,ran}
\DeclareMathOperator{\ind}{ind}
\DeclareMathOperator{\dist}{dist}
\DeclareMathOperator{\wind}{wind}
\newcommand{\DOI}[2]{\href{https://doi.org/#1}{\emph{#2}}}
\journal{J. Math. Anal. Appl.}

\begin{document}
\begin{frontmatter}
\title{Spectral variation and complex symmetry for Toeplitz operators}
\author[uesc]{Marcos S. Ferreira}
\ead{msferreira@uesc.br}
\affiliation[uesc]{organization={Departamento de Ciências Exatas, Universidade Estadual de Santa Cruz},
  city={Ilhéus},
  country={Brazil}}

\begin{abstract}
For scalar Toeplitz operators on the Hardy space, we construct a norm-convergent sequence of even unimodular symbols for which the spectra change from the unit circle to the closed unit disk at the limit. All the operators are symmetric with respect to the same conjugation. At a jump of a bounded symbol, we show that the local $L^\infty$ norm of a perturbation bounds the distance from each point of the jump segment to the perturbed essential spectrum. If $f$ is piecewise continuous and $g$ is any bounded measurable symbol, the Hausdorff distances between the spectra and between the essential spectra of $T_f$ and $T_g$ are both at most $\norm{f-g}_\infty$.
\end{abstract}

\end{frontmatter}

\section{Introduction}\label{sec:intro}

Let $\T$ be the boundary of the unit disk $\D$, with normalized Lebesgue measure. Let
$P\colon L^2(\T)\to H^2(\T)$ be the orthogonal projection onto the Hardy
space. For $f\in\Linfty$ the Toeplitz operator with symbol $f$ is
$T_f h=P(fh)$. We equip
$\Toep=\{T_f:f\in\Linfty\}$ with the operator norm. Since
$\norm{T_f-T_g}=\norm{f-g}_\infty$, continuity of the spectrum at $T_f$
relative to $\Toep$ means that
\begin{equation}\label{eq:target}
 \norm{f_n-f}_\infty\longrightarrow0
 \quad\Longrightarrow\quad
 \dH\bigl(\sigma(T_{f_n}),\sigma(T_f)\bigr)\longrightarrow0
\end{equation}
for every sequence $(f_n)$ in $\Linfty$. Here $\dH$ is the Hausdorff
distance between nonempty compact subsets of $\C$.

Farenick and Lee \cite[Theorem~2.5]{FL} proved \eqref{eq:target} for
quasicontinuous $f$ and asked whether it holds for every symbol
\cite[Problem~A]{FL}. Böttcher, Grudsky and Spitkovsky \cite{BGS}
answered this question in the negative using semi-almost periodic
symbols.

A conjugation $C$ is an antilinear isometric involution. An operator $A$
is $C$-symmetric if $CAC=A^*$, and is \emph{complex symmetric} if this
identity holds for some conjugation. Write $E(f)=\essran(f)$ and
denote the Fredholm essential spectrum by $\se$. For complex symmetric
Toeplitz operators one has $\sigma(T_f)=\se(T_f)$. In general, $\sigma(T_f)=E(f)$ implies \eqref{eq:target} by \cite[Theorem~6]{Ferreira}. Thus in the complex symmetric case it suffices to assume $\se(T_f)=E(f)$. Does complex symmetry alone give continuity, at least when all the operators share a conjugation? Outside $\Toep$ the answer is negative for elementary reasons (Remark~\ref{rem:shift}); the question concerns the Toeplitz class.

We use the canonical conjugation $Jh(z)=\overline{h(\bar z)}$ and call $b$ even if
$b(z)=b(\bar z)$ almost everywhere on $\T$.

\begin{theorem}\label{thm:neg}
There are even unimodular symbols $b_n,b$, continuous off
$\{i,-i\}$, with $E(b_n)=E(b)=\T$ and
\[
 \norm{T_{b_n}-T_b}\leq\frac{\pi}{2n},\qquad
 \sigma(T_{b_n})=\se(T_{b_n})=\T,\qquad
 \sigma(T_b)=\se(T_b)=\clD .
\]
Thus the spectrum is discontinuous even on the subspace of
$J$-symmetric Toeplitz operators.
\end{theorem}

The spectral jump itself is not new: for the semi-almost periodic
symbols of \cite{BGS}, Theorem~3 of \cite{B24} already gives spectra
equal to $\T$ along the sequence and to $\clD$ at the limit. What
Theorem~\ref{thm:neg} adds is the symmetry.
We rotate the singularity of the symbol in \cite{BGS} to $i$, keep
the upper semicircle and reflect it across the real axis. Localization
then identifies the essential spectrum of the reflected symbol. We also obtain the corresponding assertion
for each of the conjugations $C_\lambda h(z)=\overline{h(\lambda\bar z)}$,
$\lambda\in\T$, studied by Ko and Lee \cite{KL}.

For the positive result, write $[a,b]$ for the closed line segment from
$a$ to $b$ in $\C$. We say that $f$ has a jump at $\tau\in\T$ if there
are distinct numbers $a_-$ and $a_+$ such that
\begin{equation}\label{eq:jumpdef}
 \lim_{r\downarrow0}\ \operatorname*{ess\,sup}_{0<t<r}
       |f(\tau e^{\pm it})-a_\pm|=0 .
\end{equation}
We write $f(\tau\pm0)=a_\pm$ and let $D_f$ be the set of these jumps.
Define
\begin{equation}\label{eq:fset}
 F(f)=\overline{E(f)\ \cup\
       \bigcup_{\tau\in D_f}[f(\tau-0),f(\tau+0)]}.
\end{equation}
The symbol may be arbitrary away from the jumps in this definition.

\begin{theorem}\label{thm:criterion}
For all $f,g\in\Linfty$,
\begin{equation}\label{eq:excess}
 \sup_{z\in F(f)}\dist\bigl(z,\se(T_g)\bigr)
       \leq \norm{f-g}_\infty .
\end{equation}
Consequently, $F(f)\subseteq\se(T_f)$. If $\se(T_f)\subseteq F(f)$,
then both $T\mapsto\se(T)$ and $T\mapsto\sigma(T)$ are continuous
at $T_f$ relative to $\Toep$.
\end{theorem}

The inclusion $F(f)\subseteq\se(T_f)$ can also be obtained from the
Allan--Douglas local principle \cite[Theorem~5.5]{B00} together with
the piecewise continuous case. The new content of
Theorem~\ref{thm:criterion} is the quantitative bound \eqref{eq:excess},
which rests on the local estimate in Proposition~\ref{prop:jump}.

A symbol belongs to $\PC(\T)$ if both one-sided limits in
\eqref{eq:jumpdef} exist at every point, allowing the two values to agree.
This is the usual algebra of piecewise continuous symbols modulo
changes on null sets. Farenick and Lee \cite[Corollary~2.6]{FL} obtained
continuity on the class with symbols in $\PC(\T)$. Their
Theorem~2.12 and the results of Hwang and Lee \cite{HL} allow other
specified classes of approximating symbols. The estimates below impose a
condition on the base symbol $f$ alone. Böttcher \cite[p.~464]{B24}
observes that, for piecewise continuous symbols, small changes of the
symbol change the spectrum and the essential spectrum only a little.
Theorem~\ref{thm:pc} makes this quantitative for arbitrary bounded
perturbations.

\begin{theorem}\label{thm:pc}
If $f\in\PC(\T)$ and $g\in\Linfty$, then
\begin{align}
 \dH\bigl(\se(T_f),\se(T_g)\bigr)&\leq \norm{f-g}_\infty ,
       \label{eq:esspc}\\
 \dH\bigl(\sigma(T_f),\sigma(T_g)\bigr)&\leq \norm{f-g}_\infty .
       \label{eq:specpc}
\end{align}
Constant symbols show that the constant one cannot be lowered.
\end{theorem}

Theorem~\ref{thm:criterion} rests on a local index argument. We replace
the symbol away from a jump by a path tracing three sides of a rectangle.
The jump closes the rectangle. A change of Fredholm index across the jump
forces a point of the perturbed essential spectrum near the prescribed
point of the segment. To pass from the essential spectrum to the full
spectrum in Theorem~\ref{thm:pc}, we construct a continuous unimodular
function that separates the translated symbol from zero on each arc.
It allows us to compare indices even when the spectral parameter is
closer to the original essential spectrum than the size of the perturbation.
Remark~\ref{rem:outside} explains why such bounds are specific to
Toeplitz operators: in the algebra of all bounded operators, the
spectrum is discontinuous at many of the operators covered here.

\section{Spectral inclusion and localization}\label{sec:local}

For a nonempty compact set $K\subset\C$, put
$\dist(z,K)=\min_{w\in K}|z-w|$. For two such sets we use
\[
 \dH(K,L)=\max\left\{\sup_{z\in K}\dist(z,L),
                         \sup_{w\in L}\dist(w,K)\right\}.
\]
We recall the relevant facts from Toeplitz and Fredholm theory
\cite{B00,Douglas}, including the localization argument for general
bounded symbols.

\subsection{The essential range and the index}
An operator $A$ is Fredholm if its range is closed and the kernels of
$A$ and $A^*$ are finite dimensional. Its index is
$\ind A=\dim\ker A-\dim\ker A^*$. If $Q$ denotes the quotient map onto
the Calkin algebra, Atkinson's theorem gives
\[
 \se(A)=\sigma(Q(A))=\{z\in\C:A-zI\text{ is not Fredholm}\}.
\]
The Fredholm operators form an open set on which the index is locally
constant. By Coburn's alternative, a Fredholm scalar Toeplitz operator
is invertible if and only if its index is zero
\cite[Theorem~4.3]{B00}. Thus
\begin{equation}\label{eq:persistence}
 z\in\sigma(T_f)\setminus\se(T_f)
 \quad\Longrightarrow\quad
 \ind(T_f-zI)\ne0 .
\end{equation}
In particular, every such $z$ belongs to $\sigma(T_g)$ for all $g$
sufficiently close to $f$ in the $L^\infty$ norm.

\begin{lemma}\label{lem:range}
For $f,g\in\Linfty$ one has
\[
 E(f)\subseteq\se(T_f),\qquad
 \norm{T_f}=\norm{f}_\infty,\qquad
 \dH(E(f),E(g))\leq\norm{f-g}_\infty .
\]
\end{lemma}
\begin{proof}
The first two assertions are classical; see \cite[Chapter~7]{Douglas}.
For the third, $\dist(f(\tau),E(g))\leq\norm{f-g}_\infty$ for almost
every $\tau$; take essential ranges and interchange $f$ and $g$.
\end{proof}

\subsection{A local Fredholm principle}
We use the following form of the Douglas--Sarason localization theorem
\cite{DS}. Here and below, agreement on an arc means equality almost
everywhere on that arc.

\begin{lemma}\label{lem:local}
Suppose that each point of $\T$ has an open arc neighborhood on which
$f\in\Linfty$ agrees with some $h\in\Linfty$ such that $T_h$ is Fredholm.
Then $T_f$ is Fredholm.
\end{lemma}
The proof is the standard partition-of-unity argument of \cite{DS},
based on the compactness of $T_cT_u-T_{cu}$ and $T_uT_c-T_{cu}$ for
$c\in C(\T)$ and $u\in\Linfty$, and we omit it.

We will often verify the local hypothesis by finding a constant $c\ne0$
and an arc $U$ on which $\norm{(f-c)\mathbf{1}_U}_\infty<|c|$.
Extending $f|_U$ by $c$ off $U$ gives an invertible Toeplitz operator
by the Neumann series. This applies at any point of continuity where
$f$ does not vanish. It also applies whenever, for some $\alpha\in\T$
and $c_0>0$,
\begin{equation}\label{eq:hp}
       \operatorname{Re}(\bar\alpha f)\geq c_0
             \quad\text{almost everywhere on }U.
\end{equation}
Indeed, taking $c=M\alpha$ gives
$|f-c|^2\leq M^2-2Mc_0+\norm{f}_\infty^2<M^2$ almost everywhere
on $U$ for sufficiently large $M$.

\section{Discontinuity for a fixed conjugation}\label{sec:reflection}

If $A$ is $C$-symmetric, then $C$ maps $\ker(A-zI)$ isometrically
onto $\ker((A-zI)^*)$ for every $z\in\C$. Thus if $A-zI$ is semi-Fredholm,
meaning that it has closed range and at least one of these kernels is
finite dimensional, it is Fredholm of index zero. For $A=T_f$,
Coburn's alternative now gives
\begin{equation}\label{eq:cs}
 T_f\text{ complex symmetric}\quad\Longrightarrow\quad
             \sigma(T_f)=\se(T_f)
\end{equation}
as in \cite[Proposition~3]{Ferreira}. In particular, requiring
$T_f-zI$ to be semi-Fredholm for all $z\notin E(f)$ would recover
$\se(T_f)=E(f)$ in the complex symmetric case.

\subsection{Reflection of the symbol}
For $u\in\Linfty$ write $\widetilde u(z)=u(\bar z)$ on $\T$. In the
basis $1,z,z^2,\ldots$ the entries of $T_u$ are
$\widehat u(j-k)$ for $j,k\geq0$. Transposing this matrix gives
\begin{equation}\label{eq:transpose}
 T_{\widetilde u}-wI=J(T_u-wI)^*J,\qquad w\in\C .
\end{equation}
Hence reflection preserves Fredholmness at the same spectral parameter
and reverses the index, $\ind(T_{\widetilde u}-wI)=-\ind(T_u-wI)$,
and even symbols give $J$-symmetric Toeplitz operators. For $\omega\in\T$
the unitary $V_\omega h(z)=h(\bar\omega z)$ satisfies
\begin{equation}\label{eq:rotation}
 V_\omega T_u V_\omega^*=T_{u(\bar\omega\,\cdot)} .
\end{equation}

\begin{lemma}\label{lem:reflection}
Let $a$ be unimodular and continuous on $\T\setminus\{1\}$. Define
\begin{equation}\label{eq:reflection}
 (Ra)(e^{it})=a\bigl(e^{i(|t|-\pi/2)}\bigr),\qquad -\pi\leq t\leq\pi .
\end{equation}
Then $Ra$ is even, is continuous off $\{i,-i\}$, and satisfies
\[
 \se(T_{Ra})\setminus\T=\se(T_a)\setminus\T.
\]
If every point of $\T$ is a cluster value of $a$ at $1$, then
$E(Ra)=\T$ and $\sigma(T_{Ra})=\se(T_a)$.
\end{lemma}

\begin{proof}
Put $u(z)=a(-iz)$. On the upper semicircle $Ra=u$, and on the lower
semicircle $Ra=\widetilde u$. The two definitions agree continuously
at $1$ and $-1$. Each half of \eqref{eq:reflection} is obtained by a
measure-preserving change of variable onto the right semicircle, so
$R$ is well defined on equivalence classes and $\norm{Ra}_\infty\leq
\norm{a}_\infty$.

Fix $w\notin\T$. Suppose first that $T_a-wI$ is Fredholm. By
\eqref{eq:transpose} and \eqref{eq:rotation}, $T_u-wI$ and
$T_{\widetilde u}-wI$ are Fredholm. They give local models for
$Ra-w$ at $i$ and $-i$, respectively. At all other points $Ra-w$
is continuous and nonzero. Lemma~\ref{lem:local} gives Fredholmness
of $T_{Ra}-wI$.

Conversely, if $T_{Ra}-wI$ is Fredholm, then $Ra-w$ is a local
model for $u-w$ near $i$. The latter symbol is continuous and nonzero
everywhere else. Another application of Lemma~\ref{lem:local}, followed
by \eqref{eq:rotation}, gives Fredholmness of $T_a-wI$.

Under the cluster value assumption, the restriction of $a$ to every
open arc about $1$ has essential range $\T$. Indeed, every neighborhood
of a cluster value has a preimage containing an open subarc by continuity
away from $1$. The arc copied in \eqref{eq:reflection} therefore gives
$E(Ra)=E(a)=\T$. Lemma~\ref{lem:range} puts the whole circle in both
essential spectra. The conclusion follows from \eqref{eq:cs}.
\end{proof}

\subsection{The oscillatory symbols}
We use a variant of the example of Böttcher, Grudsky and Spitkovsky
\cite{BGS}, following the explicit construction in
\cite[Theorem~3 and pp.~464--465]{B24}.
Let $\beta$ be the continuous $2\pi$-periodic function defined on
$[-\pi,\pi]$ by $\beta(x)=2\pi-2|x|$. For $0\leq s\leq1$, set
\begin{equation}\label{eq:osc}
 q(x)=\frac{x-i}{x+i},\qquad
 a_s(q(x))=\exp\bigl(i(s\arctan x-\beta(x))\bigr),\qquad x\in\R .
\end{equation}
The map $q$ carries $\R$ onto $\T\setminus\{1\}$ and the value of
$a_s$ at $1$ is immaterial. For $s_n=1-1/n$, the spectral computation
from \cite{B24,BGS}, based on Sarason's Fredholm criterion for
semi-almost periodic symbols \cite{Sar}, gives
\begin{equation}\label{eq:original}
          \se(T_{a_{s_n}})=\T,\qquad \se(T_{a_1})=\clD .
\end{equation}
Replacing $\beta$ by $-\beta$ in \eqref{eq:osc} replaces $a_s$ by
$\overline{\widetilde{a_s}}$, and
$T_{\overline{\widetilde u}}=(T_{\widetilde u})^*=JT_uJ$ by
\eqref{eq:transpose}. This conjugates spectra and essential spectra,
and $\T$ and $\clD$ are invariant under conjugation, so
\eqref{eq:original} does not depend on the sign of $\beta$. In fact
\cite[Theorem~3]{B24} identifies the full spectra as well, but
\eqref{eq:original} is the only spectral information about the original
symbols that we need.

\begin{proof}[Proof of Theorem~\ref{thm:neg}]
Take $b_n=Ra_{s_n}$ and $b=Ra_1$. For fixed $s$ and $\zeta\in\T$,
choose $y\in[-\pi,\pi]$ with
$\exp(i(s\pi/2-\beta(y)))=\zeta$. Such a choice is possible since
$\beta([-\pi,\pi])=[0,2\pi]$. For $x_k=y+2\pi k$ we have $q(x_k)\to1$
and $a_s(q(x_k))\to\zeta$ as $k\to\infty$. Thus each $a_s$ satisfies
the cluster value assumption of Lemma~\ref{lem:reflection}.
Applying that lemma to \eqref{eq:original} proves all the spectral
equalities. Moreover,
\[
 \norm{T_{b_n}-T_b}
 \leq \norm{a_{s_n}-a_1}_\infty
 =\sup_{x\in\R}2\sin\frac{|\arctan x|}{2n}
 =2\sin\frac{\pi}{4n}<\frac{\pi}{2n}.
\]
Since $\dH(\T,\clD)=1$, the spectral map is discontinuous at $T_b$
even within the $J$-symmetric subspace.
\end{proof}

\begin{corollary}\label{cor:lambda}
For each fixed $\lambda\in\T$, the spectrum is discontinuous on the
space of $C_\lambda$-symmetric Toeplitz operators.
\end{corollary}
\begin{proof}
Choose $\omega\in\T$ with $\omega^2=\lambda$. Direct computation gives
$V_\omega J V_\omega^*=C_\lambda$. Conjugating every operator in
Theorem~\ref{thm:neg} by the same $V_\omega$ preserves the norm distances
and the spectra. Formula~\eqref{eq:rotation} preserves the Toeplitz form.
\end{proof}

\begin{remark}\label{rem:points}
The symbols $b_n$ themselves satisfy $\sigma(T_{b_n})=E(b_n)$,
so each $T_{b_n}$ is a point of continuity relative to all of $\Toep$
by \cite[Theorem~6]{Ferreira}. The limit $T_b$ is a point of
discontinuity even relative to the smaller subspace. In particular,
neither set of continuity points is closed in its respective domain.
This also follows from a theorem of Fort \cite{Fort}. Both domains are
complete metric spaces, and the points of continuity of an upper
semicontinuous map with compact values on such a space form a residual,
hence dense, set. A single point of discontinuity therefore prevents
this set from being closed.
\end{remark}

\begin{remark}\label{rem:shift}
Outside the Toeplitz class, a fixed conjugation gives no continuity, for
elementary reasons. On $\ell^2(\Z)$ with its standard basis $(e_n)$, let
$W_\varepsilon e_n=w_ne_{n+1}$, where $w_0=\varepsilon\in[0,1]$ and
$w_n=1$ for $n\ne0$. Since $w_{-n}=w_n$, each $W_\varepsilon$ is
$C$-symmetric for the conjugation
$C\bigl(\sum_nc_ne_n\bigr)=\sum_n\bar c_ne_{1-n}$. For $\varepsilon>0$,
$W_\varepsilon$ is a rank-one perturbation of the bilateral shift, so
$\se(W_\varepsilon)=\T$ with index zero off $\T$. The recursion
$w_{n-1}x_{n-1}=\lambda x_n$ shows that $W_\varepsilon-\lambda I$ is
injective for $|\lambda|\ne1$, hence $\sigma(W_\varepsilon)=\T$. On the
other hand, $W_0$ is unitarily equivalent to $S^*\oplus S$, where $S$ is
the unilateral shift, so $\sigma(W_0)=\clD$, while
$\norm{W_\varepsilon-W_0}=\varepsilon$. Theorem~\ref{thm:neg} shows that
the same phenomenon occurs inside $\Toep$.
\end{remark}

\section{Stability of a jump segment}\label{sec:jumps}

For $p\in\PC(\T)$ use the representative $p(\tau)=p(\tau+0)$.
As the argument increases, complete the path of $p$ by inserting at
each jump the directed segment from $p(\tau-0)$ to $p(\tau+0)$.
Denote this oriented curve by $p^\#$. Its trace is $F(p)$. The Fredholm and index formulas are
\begin{equation}\label{eq:pctheory}
 \se(T_p)=F(p),\qquad
 \ind(T_p-wI)=-\wind(p^\#,w)\quad (w\notin F(p)).
\end{equation}
We use \cite[Theorem~4.5]{B00} for these classical formulas.

For $\tau\in\T$ put $U_r(\tau)=\{\tau e^{it}:|t|<r\}$ and define
\begin{equation}\label{eq:localerror}
 \eta_\tau(f,g)=\lim_{r\downarrow0}
     \norm{(f-g)\mathbf1_{U_r(\tau)}}_\infty .
\end{equation}
This limit exists by monotonicity. Its value is at most
$\norm{f-g}_\infty$ and depends only on the behavior of the two
symbols near $\tau$.

\begin{proposition}\label{prop:jump}
If $f$ has a jump at $\tau$ with one-sided limits $a_-$ and $a_+$,
then for every $g\in\Linfty$,
\begin{equation}\label{eq:localbound}
 \sup_{z\in[a_-,a_+]}\dist(z,\se(T_g))\leq\eta_\tau(f,g).
\end{equation}
\end{proposition}

\begin{proof}
Put $\eta=\eta_\tau(f,g)$. For either sign, $\dist(a_\pm,E(g))\leq\eta$.
Indeed, for each $\varepsilon>0$, on a sufficiently short one-sided arc
$g$ lies almost everywhere within $\eta+\varepsilon$ of the corresponding
limit. Lemma~\ref{lem:range} proves the bound at the endpoints.

Rotate the argument so that $\tau=1$. The affine transformation
\[
            v\longmapsto\frac{2v-a_+-a_-}{a_+-a_-}
\]
sends $a_-$ to $-1$ and $a_+$ to $1$.
Applied to both symbols, it transforms their essential spectra by the
same map and scales both sides of \eqref{eq:localbound} by the same
factor. It therefore suffices to take $a_-=-1$, $a_+=1$ and prove the
estimate at $x\in(-1,1)$.

Suppose to the contrary that we can choose
\begin{equation}\label{eq:rho}
 \eta<\rho<\dist(x,\se(T_g)).
\end{equation}
Let $L_\rho=[x-i\rho,x+i\rho]$ and $w_\pm=x\pm i\rho$. As $t$ runs
from $0$ to $2\pi$, let $p(e^{it})$ traverse linearly, in three equal
time intervals, the polygonal path $\Gamma$ through
\[
        1,\quad 1+2i\rho,\quad -1+2i\rho,\quad -1 .
\]
The jump at $1$ closes this path along $[-1,1]$, giving the positively
oriented boundary of a rectangle (Figure~\ref{fig:rectangle}).
The segment $L_\rho$ misses $\Gamma$, with $w_+$ inside the rectangle
and $w_-$ outside. By \eqref{eq:pctheory},
\begin{equation}\label{eq:indices}
 \ind(T_p-w_+I)=-1,\qquad \ind(T_p-w_-I)=0 .
\end{equation}

\begin{figure}[htbp]
\centering
\begin{tikzpicture}[x=3.35cm,y=3.35cm,font=\small,>=stealth]
  \fill[curve!5] (-1,0) rectangle (1,.84);
  \draw[very thick,curve] (1,0)--(1,.84)--(-1,.84)--(-1,0);
  \draw[very thick,curve,->] (1,.22)--(1,.46);
  \draw[very thick,curve,->] (.65,.84)--(.36,.84);
  \draw[very thick,curve,->] (-1,.62)--(-1,.38);
  \draw[thick,dashed] (-1,0)--(1,0);
  \draw[thick,->] (-.67,0)--(-.39,0);
  \draw[very thick] (.13,-.42)--(.13,.42);
  \fill (.13,-.42) circle (.58pt) node[right=3pt] {$w_-$};
  \fill (.13,.42) circle (.58pt) node[right=3pt] {$w_+$};
  \fill (.13,0) circle (.52pt) node[below left=1pt] {$x$};
  \node[left=2pt] at (.13,.25) {$L_\rho$};
  \node[curve,above=3pt] at (0,.84) {$\Gamma$};
  \node[below left=1pt] at (-1,0) {$-1$};
  \node[below right=1pt] at (1,0) {$1$};
  \node[above left=1pt] at (-1,.84) {$-1+2i\rho$};
  \node[above right=1pt] at (1,.84) {$1+2i\rho$};
  \node[font=\footnotesize] at (-.57,.45) {index $-1$};
  \node[font=\footnotesize] at (-.57,-.25) {index $0$};
\end{tikzpicture}
\caption{The three solid sides form the path $\Gamma$. The dashed
jump segment closes the rectangle. The index changes between the two
endpoints of $L_\rho$.}
\label{fig:rectangle}
\end{figure}
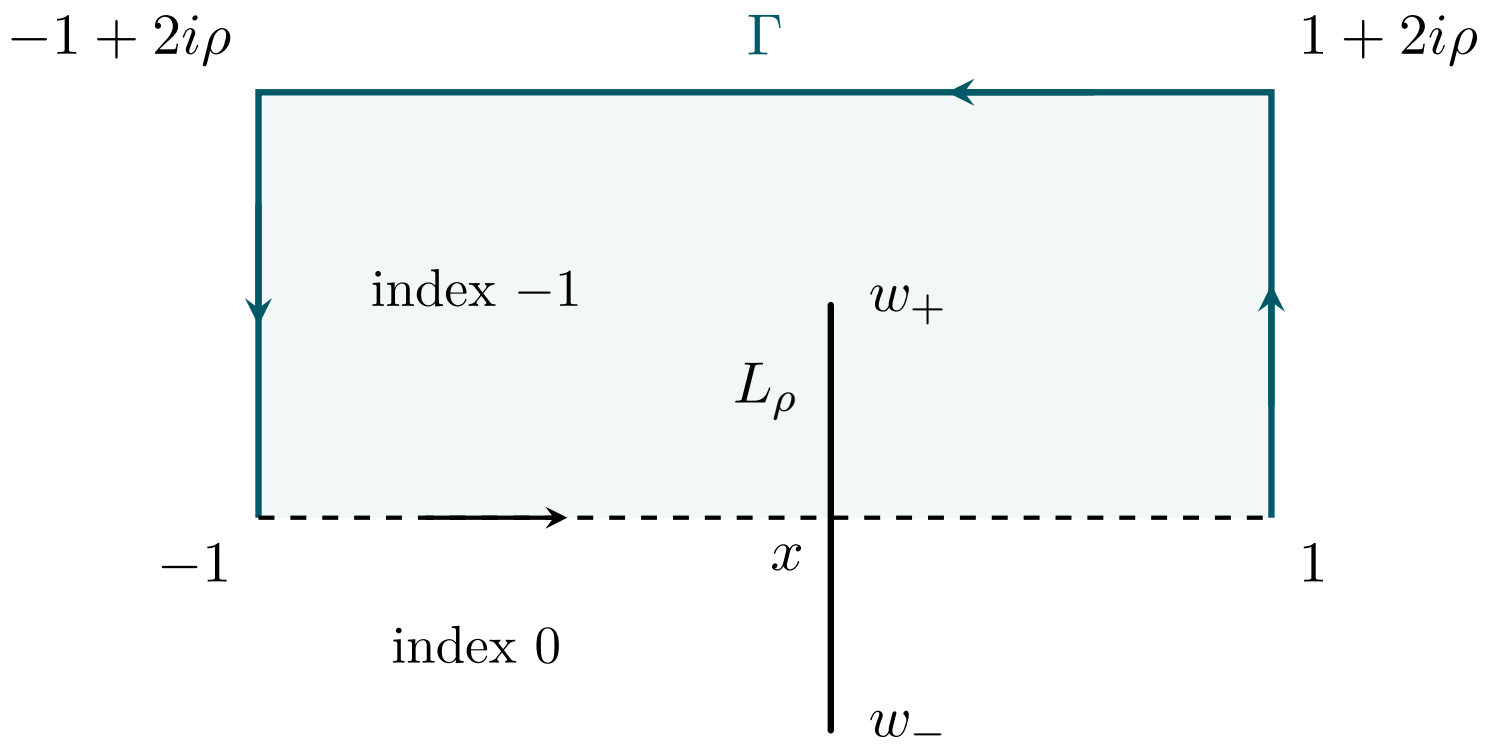

Choose $\eta<q<\rho$. For $r>0$ sufficiently small, on the two
sides $0<\pm t<2r$ we have
\begin{equation}\label{eq:caps}
 |g(e^{it})-a_\pm|<q,\qquad |p(e^{it})-a_\pm|<q,\qquad
 \operatorname{Re}p(e^{it})=a_\pm
\end{equation}
almost everywhere. By \eqref{eq:rho} and Lemma~\ref{lem:range},
$|g-x|>\rho$ almost everywhere. Consequently, on the respective sides,
$|g-a_\pm|<|g-x|$. Squaring shows that
\begin{equation}\label{eq:side}
 \operatorname{Re}(g-x)>\frac{1-x}{2}\quad(t>0),\qquad
 \operatorname{Re}(g-x)<-\frac{1+x}{2}\quad(t<0).
\end{equation}
This separation works even when $\rho$ exceeds the distance from $x$
to the nearer endpoint.

Define $h=g$ on $U_r(1)$ and $h=p$ elsewhere, and set
$h_s=(1-s)p+sh$ for $0\leq s\leq1$. We check the local Fredholm
condition for $h_s-\mu$ at every point other than $1$, simultaneously
for all $\mu\in L_\rho$. On either side of $1$ in $U_{2r}(1)$,
\eqref{eq:caps} and \eqref{eq:side} give the same strict bounds on
$\operatorname{Re}(h_s-\mu)$ as in \eqref{eq:side}, since
$\operatorname{Re}\mu=x$. Thus \eqref{eq:hp} applies even at the two
endpoints of the arc used to define $h$. Outside the closed arc
$\overline{U_r(1)}$, $p-\mu$ is continuous and nonzero.

At $1$ itself, \eqref{eq:caps} gives
$|\operatorname{Im} h_s|\leq q<\rho$ almost everywhere near $1$. Thus
$h_s-w_+$ and $h_s-w_-$ satisfy \eqref{eq:hp} there with opposite
choices of $\alpha$. Lemma~\ref{lem:local} now implies that
$T_{h_s}-w_\pm I$ are Fredholm for every $s$. Both indices in
\eqref{eq:indices} persist at $s=1$. Since the indices differ,
some $\mu\in L_\rho$ must belong to $\se(T_h)$.

On the other hand, \eqref{eq:rho} gives $\mu\notin\se(T_g)$.
As $h=g$ near $1$, $g-\mu$ supplies the remaining local Fredholm model
for $h-\mu$. Another application of Lemma~\ref{lem:local} contradicts
$\mu\in\se(T_h)$, proving \eqref{eq:localbound}.
\end{proof}

\section{Continuity and Hausdorff bounds}\label{sec:bounds}

\begin{proof}[Proof of Theorem~\ref{thm:criterion}]
Write $\delta=\norm{f-g}_\infty$. Lemma~\ref{lem:range} gives
$\dist(z,\se(T_g))\leq\delta$ for every $z\in E(f)$.
Since $\eta_\tau(f,g)\leq\delta$ at every jump,
Proposition~\ref{prop:jump} gives the same bound on each jump segment. The distance function is continuous, so the same estimate
holds on the closure in \eqref{eq:fset}. Taking $g=f$ in
\eqref{eq:excess} yields $F(f)\subseteq\se(T_f)$.

Suppose now that $\se(T_f)\subseteq F(f)$, and let
$\norm{f_n-f}_\infty\to0$. The spectrum is upper semicontinuous
in every unital Banach algebra, by the resolvent identity and compactness
away from the spectrum. Applying this fact in the Calkin algebra gives
\[
 \sup_{z\in\se(T_{f_n})}\dist(z,\se(T_f))\longrightarrow0 .
\]
Estimate \eqref{eq:excess} gives convergence in the opposite direction,
hence continuity of the essential spectrum.

For $z\in\se(T_f)$ we now have $\dist(z,\sigma(T_{f_n}))\to0$.
For $z\in\sigma(T_f)\setminus\se(T_f)$, \eqref{eq:persistence}
gives $z\in\sigma(T_{f_n})$ for all sufficiently large $n$. These
pointwise conclusions are uniform on $\sigma(T_f)$ by a finite
net argument, since the distance functions are $1$-Lipschitz.
Upper semicontinuity in the operator algebra completes the proof.
\end{proof}

For Theorem~\ref{thm:pc} we must control the spectral points of nonzero
index as well. We first record two consequences of localization.

\begin{lemma}\label{lem:phase}
Let $f\in\PC(\T)$ and $w\notin F(f)$. For each
$0\leq d<\dist(w,F(f))$ there are a continuous $u\colon\T\to\T$ and
a number $b>d$ such that
\begin{equation}\label{eq:phase}
    \operatorname{Re}\bigl(\bar u(f-w)\bigr)\geq b
        \quad\text{almost everywhere on }\T .
\end{equation}
\end{lemma}
\begin{proof}
Fix $d<b<\dist(w,F(f))$. For each $\tau\in\T$ let $v_\tau$ be
the point nearest zero on $[f(\tau-0),f(\tau+0)]-w$, allowing a
degenerate segment. This segment lies in $F(f)$: its endpoints belong
to $E(f)$ and, at a jump, the whole segment enters \eqref{eq:fset}.
Hence $|v_\tau|>b$. With $\alpha_\tau=v_\tau/|v_\tau|$, the projection
property of a closed convex set gives
$\operatorname{Re}(\bar\alpha_\tau v)\geq |v_\tau|$ for every $v$
on that segment. By the one-sided limits, on an open arc about $\tau$
we have $\operatorname{Re}(\bar\alpha_\tau(f-w))\geq b$ almost everywhere.

Choose a finite subcover and a continuous partition of unity $(c_j)$
subordinate to it. The function $v=\sum_j c_j\alpha_{\tau_j}$
satisfies $|v|\leq1$ and $\operatorname{Re}(\bar v(f-w))\geq b$
almost everywhere. In particular, $|v|\geq b/\norm{f-w}_\infty$
almost everywhere, hence everywhere by continuity. Normalizing
$u=v/|v|$ gives \eqref{eq:phase}.
\end{proof}

\begin{lemma}\label{lem:shift}
Let $g\in\Linfty$ and let $\psi\colon\T\to\C$ be continuous.
If $\psi(\T)\cap\se(T_g)=\varnothing$, then $T_{g-\psi}$ is Fredholm.
\end{lemma}
\begin{proof}
On a short arc $U$ about $\tau\in\T$, the symbol $g-\psi$ agrees with
$g-\psi(\tau)-(\psi-\psi(\tau))\mathbf1_U$, which defines a small
perturbation of the Fredholm operator $T_g-\psi(\tau)I$.
Apply Lemma~\ref{lem:local}.
\end{proof}

\begin{proposition}\label{prop:index}
Suppose $f\in\PC(\T)$, $g\in\Linfty$, $\delta=\norm{f-g}_\infty$
and $w\notin F(f)$. If at least one of the two inequalities
\begin{equation}\label{eq:alternative}
      \dist(w,F(f))>\delta,\qquad
      \dist(w,\se(T_g))>\delta
\end{equation}
holds, then $T_g-wI$ is Fredholm and
$\ind(T_g-wI)=\ind(T_f-wI)$.
\end{proposition}
\begin{proof}
If the first inequality holds, use Lemma~\ref{lem:phase} with
$d=\delta$. For $0\leq t\leq1$,
\[
   \operatorname{Re}\bigl(\bar u(f-w+t(g-f))\bigr)
                   \geq b-\delta>0 \quad\text{almost everywhere}.
\]
Every symbol on this path defines a Fredholm operator. Indeed, near
any $\tau$ we may replace $u$ by $u(\tau)$ while retaining a positive
lower bound, by continuity of $u$ and boundedness of the symbol.
Now use \eqref{eq:hp} and Lemma~\ref{lem:local}. The index is constant
along the path.

Suppose instead that the second inequality holds. Take
$\delta<r<\dist(w,\se(T_g))$ and use Lemma~\ref{lem:phase} with $d=0$.
Join $f-w$ to $g-w$ by the three straight segments
\begin{equation}\label{eq:threepaths}
 f-w\ \longrightarrow\ f-w+ru\ \longrightarrow\
       g-w+ru\ \longrightarrow\ g-w .
\end{equation}
After multiplication by $\bar u$, the real part along the first segment
is at least $b$ and along the second it is at least $b+r-\delta>0$.
The preceding local argument applies to both. On the last segment
the symbols are $g-\psi_s$, where $\psi_s=w-sru$ and $s$ decreases
from $1$ to $0$. Each $\psi_s$ takes its values in the closed disk of
radius $r$ about $w$, disjoint from $\se(T_g)$. Lemma~\ref{lem:shift}
therefore gives Fredholmness along the last segment. Thus the indices
at the two ends of \eqref{eq:threepaths} agree.
\end{proof}

\begin{proof}[Proof of Theorem~\ref{thm:pc}]
Set $K=\se(T_f)=F(f)$ and $\delta=\norm{f-g}_\infty$.
By the first alternative in Proposition~\ref{prop:index}, every $w$ with
$\dist(w,K)>\delta$ lies outside $\se(T_g)$. Moreover, at these points,
$w\in\sigma(T_g)$ if and only if $w\in\sigma(T_f)$ by Coburn's
alternative. Hence
\[
 \sup_{w\in\se(T_g)}\dist(w,K)\leq\delta,\qquad
 \sup_{w\in\sigma(T_g)}\dist(w,\sigma(T_f))\leq\delta .
\]
Theorem~\ref{thm:criterion} supplies the reverse estimate for the
essential spectra, proving \eqref{eq:esspc}.

For the full spectra, suppose $w\in\sigma(T_f)$ and
$\dist(w,\sigma(T_g))>\delta$. Then $\dist(w,\se(T_g))>\delta$,
so $w\notin K$ by \eqref{eq:esspc}. By \eqref{eq:persistence},
$\ind(T_f-wI)\ne0$. The second alternative in
Proposition~\ref{prop:index} gives the same nonzero index for the
invertible operator $T_g-wI$, a contradiction. This proves
\eqref{eq:specpc}. Taking two distinct constant symbols gives equality
in both estimates.
\end{proof}

\begin{remark}\label{rem:normal}
With $K$ and $\delta$ as in the proof, the inclusion of $\se(T_g)$ in
the closed $\delta$-neighborhood of $K$ can also be seen directly. The
$C^*$-algebra generated by Toeplitz operators with piecewise continuous
symbols is commutative modulo the compact operators
\cite[Proposition~6.3]{B00}. Hence $Q(T_f)$ is normal and
$\norm{(Q(T_f)-wI)^{-1}}=1/\dist(w,K)$, so the Neumann series shows that
$Q(T_g)-wI$ is invertible when $\dist(w,K)>\delta$.
Proposition~\ref{prop:index} is still needed to compare the indices.
\end{remark}

\begin{remark}\label{rem:local}
The estimate in Proposition~\ref{prop:jump} uses no global bound on
$g-f$ other than essential boundedness. For example, if $f$ has a jump
at $\tau$ and $\eta_\tau(f,g)=0$, the full segment belongs to
$\se(T_g)$ regardless of the behavior of $g$ away from $\tau$.
At each singular point of the limit symbol in Theorem~\ref{thm:neg},
both one-sided cluster sets are the entire unit circle. Indeed, one
can also let $k\to-\infty$ in the proof of that theorem, choosing
$y$ with $\exp(i(-\pi/2-\beta(y)))=\zeta$. Thus the jump estimate
does not apply there.
\end{remark}

\section{Examples and a geometric criterion}\label{sec:examples}

\begin{example}[A triangular spectrum]\label{ex:triangle}
For $-\pi\leq t\leq\pi$, set
\[
 f(e^{it})=
 \begin{cases}
 0,&0\leq |t|<\pi/4,\\
 1,&\pi/4\leq |t|<\pi/2,\\
 i,&\pi/2\leq |t|<3\pi/4,\\
 0,&3\pi/4\leq |t|\leq\pi .
 \end{cases}
\]
The symbol is even and $E(f)=\{0,1,i\}$. By \eqref{eq:cs} and
\eqref{eq:pctheory},
\[
       \sigma(T_f)=\se(T_f)=[0,1]\cup[1,i]\cup[i,0].
\]
Thus $E(f)$ consists of the three vertices, while the spectrum contains
all three sides. Theorem~\ref{thm:pc} gives
$\dH(\sigma(T_f),\sigma(T_g))\leq \norm{f-g}_\infty$ for every
$g\in\Linfty$. Connectedness and the three vertices alone would
permit a compact limit consisting of only two sides. The local index
argument ensures that the third side persists as well.
\end{example}

\begin{example}[Oscillation at one point]\label{ex:oscillation}
Modify the symbol in Example~\ref{ex:triangle} on $0<|t|<\pi/8$ by setting
\[
        h(e^{it})=\mathbf1_{\{\sin(1/|t|)>0\}},
\]
and put $h=f$ elsewhere. This even symbol has no one-sided limit at
$1$, so $h\notin\PC(\T)$. The three original jumps on the upper
semicircle still give the three sides of the triangle in $F(h)$.
The symbol $h$ also jumps at $t=\pm1/(k\pi)$, $k\geq1$, and at
$t=\pm\pi/8$, but all these jumps join $0$ and $1$, so they add
nothing to $F(h)$.

To see that no further points enter $\se(T_h)$, take $w$ off the three
sides. Near every point of $\T$, $h$ agrees with either $f$ or the real
symbol $k=\mathbf1_{\{h=1\}}$. Indeed, $h=k$ on $|t|<\pi/4$, while
$h=f$ on $|t|>\pi/8$. Both $T_f-wI$ and $T_k-wI$ are invertible,
the latter because $0\leq T_k\leq I$ and $w\notin[0,1]$.
Lemma~\ref{lem:local}, Theorem~\ref{thm:criterion} and \eqref{eq:cs}
now give
\[
   \sigma(T_h)=\se(T_h)=F(h)=[0,1]\cup[1,i]\cup[i,0].
\]
Thus Theorem~\ref{thm:criterion} gives continuity at $T_h$ even though
$h$ is not piecewise continuous and $E(h)$ contains only the vertices.
\end{example}

There is also a sufficient condition that requires no one-sided
limits. We state it in terms of $F(f)$ to include the points already
accounted for by Theorem~\ref{thm:criterion}.

\begin{proposition}\label{prop:geom}
Suppose the only compact connected set $K$ satisfying
\begin{equation}\label{eq:minimal}
               F(f)\subseteq K\subseteq\sigma(T_f)
\end{equation}
is $\sigma(T_f)$ itself. Then the spectrum is continuous at $T_f$
relative to $\Toep$. In particular, it suffices that $\sigma(T_f)$
be a simple arc with both endpoints in $E(f)$.
\end{proposition}
\begin{proof}
Suppose $\norm{f_n-f}_\infty\to0$. The spectra $\sigma(T_{f_n})$ lie
in a fixed closed disk. By compactness of the hyperspace of nonempty
compact subsets of that disk, every subsequence has a further subsequence
converging in Hausdorff distance to some $K$. By Widom's theorem
\cite{Widom} each spectrum is connected. The limit $K$ is also connected.
Indeed, a separation of $K$ into two disjoint nonempty compact sets would give
disjoint open neighborhoods whose union contains every sufficiently
late spectrum in the subsequence and each of which meets that spectrum.
By \eqref{eq:excess} and upper semicontinuity, $K$ satisfies
\eqref{eq:minimal}. All such limits equal $\sigma(T_f)$ by hypothesis.
This proves \eqref{eq:target}. A connected subset of an arc containing
both endpoints is the entire arc.
\end{proof}

\begin{example}[Real symbols]\label{ex:real}
For real $f$, let $m_f$ and $M_f$ be its essential infimum and
supremum. The operator inequalities $m_f I\leq T_f\leq M_f I$ and
Lemma~\ref{lem:range} place the spectrum in $[m_f,M_f]$ and put both
endpoints in it. Connectedness gives $\sigma(T_f)=[m_f,M_f]$, a classical theorem of
Hartman and Wintner \cite{HW}.
Proposition~\ref{prop:geom} proves continuity even for complex-valued
approximating symbols. The case $m_f=M_f$ follows directly from
\eqref{eq:minimal}. In particular, for $f=\mathbf1_A$ with
$0<m(A)<1$ the essential range is $\{0,1\}$ and the spectrum is
$[0,1]$, without any regularity requirement on the measurable set $A$.

In fact, for every real $f\in\Linfty$ and every complex $g\in\Linfty$,
\begin{equation}\label{eq:real}
          \dH(\sigma(T_f),\sigma(T_g))\leq\norm{f-g}_\infty .
\end{equation}
To see this, put $S=\sigma(T_g)$ and $\delta=\norm{f-g}_\infty$.
Since $T_f$ is self-adjoint, its resolvent norm off $[m_f,M_f]$ is
the reciprocal of the distance to that interval. The Neumann series
places $S$ in the closed $\delta$-neighborhood of $[m_f,M_f]$.
By Lemma~\ref{lem:range}, $S$ meets the closed disks of radius $\delta$
about $m_f$ and $M_f$.

Suppose $\dist(x,S)>\delta$ for some $m_f<x<M_f$. Any $z$ in the
first of these disks that belongs to $S$ satisfies
$|z-m_f|\leq\delta<|z-x|$, so $\operatorname{Re}z<x$. Similarly,
the second disk contains a point of $S$ to the right of $x$.
Connectedness gives a point $x+iy\in S$. But $|y|\leq\delta$ by the
first inclusion, a contradiction. This proves \eqref{eq:real}.
\end{example}

\begin{remark}\label{rem:outside}
The constant one in \eqref{eq:specpc} and \eqref{eq:real} depends on
the Toeplitz structure: the connectedness of spectra, the inclusion
$E(g)\subseteq\sigma(T_g)$ and the local index. Without this structure
the analogous bound fails, already for $2\times2$ matrices. If
\[
 A=\begin{pmatrix}0&0\\0&1\end{pmatrix},\qquad
 B=\begin{pmatrix}1/2&1/2\\-1/2&3/2\end{pmatrix},
\]
then $A$ is self-adjoint, $\sigma(B)=\{1\}$ and $\norm{A-B}=1/\sqrt2$,
while $\dH(\sigma(A),\sigma(B))=1$.

Moreover, in the algebra of all bounded operators on $H^2(\T)$ the
spectrum is discontinuous at many of the operators covered above.
Let $f$ be real and nonconstant, and let $c\in[m_f,M_f]$. Then
$T_f-cI$ is self-adjoint with connected spectrum containing $0$, so
by Herrero's theorem \cite{Herrero} it is a norm limit of nilpotent
operators $N_k$. The operators $cI+N_k$ converge to $T_f$ and have
spectrum $\{c\}$. The operator $T_f$ of Example~\ref{ex:triangle} is
also a norm limit of nilpotent operators, by the theorem of Apostol,
Foia\c{s} and Voiculescu \cite{AFV}: its spectrum and essential spectrum
are connected and contain $0$, and, by Section~\ref{sec:reflection},
$T_f-\lambda I$ is semi-Fredholm only when it is Fredholm of index zero.
Compare the characterization of the points of spectral continuity by
Conway and Morrel \cite{CM}. Thus \eqref{eq:specpc} and \eqref{eq:real}
express a property of the class $\Toep$ rather than of the individual
operators.
\end{remark}




\section*{IA use} 
The author used ChatGPT 6.3 Astra (OpenAI) and Claude Opus 5.5 (Anthropic) to develop mathematical ideas, check proofs and review the literature. The author assumes full responsibility for its content.

\end{document}